\documentclass[reqno, 11pt]{article}

\usepackage{enumerate}
\usepackage{needspace}
\usepackage{latexsym}
\usepackage{amsmath}
\usepackage{amsfonts}
\usepackage{amsthm}
\usepackage{amssymb,mathtools}
\usepackage{newlfont}
\usepackage{graphics}
\usepackage{color}
\usepackage{float}
\usepackage{diagbox}
\usepackage{tocloft}
\usepackage{titlesec}
\usepackage{booktabs,array,longtable,enumitem,microtype}
\usepackage{extpfeil}
\usepackage{centernot}

\usepackage[linesnumbered,ruled,vlined]{algorithm2e}
\usepackage{url}

\usepackage[margin=1in]{geometry}

\usepackage{tabularx}
\usepackage[T1]{fontenc}
\usepackage{lmodern}
\usepackage{rotating}
\usepackage{multirow}
\usepackage{extarrows}
\usepackage[sort,compress,numbers]{natbib}
\usepackage[utf8]{inputenc}
\usepackage{xcolor}
\usepackage{listings}
\usepackage{aliascnt}
\usepackage[pagebackref,colorlinks=true,linkcolor=blue,citecolor=red,urlcolor=blue]{hyperref}
\usepackage[nameinlink,noabbrev,capitalize]{cleveref}
\numberwithin{equation}{section}

\setlist[enumerate]{label=\textup{(\roman*)},leftmargin=*}
\newtheorem{theorem}{Theorem}[section]
\newaliascnt{proposition}{theorem}
\newtheorem{proposition}[proposition]{Proposition}
\aliascntresetthe{proposition}
\newaliascnt{lemma}{theorem}
\newtheorem{lemma}[lemma]{Lemma}
\aliascntresetthe{lemma}
\newaliascnt{corollary}{theorem}

\aliascntresetthe{corollary}

\theoremstyle{definition}
\newaliascnt{definition}{theorem}

\aliascntresetthe{definition}
\newaliascnt{remark}{theorem}

\aliascntresetthe{remark}
\newaliascnt{example}{theorem}

\aliascntresetthe{example}
\newaliascnt{conjecture}{theorem}
\newtheorem{conjecture}[conjecture]{Conjecture}
\aliascntresetthe{conjecture}
\newaliascnt{question}{theorem}

\aliascntresetthe{question}
\newaliascnt{problem}{theorem}

\aliascntresetthe{problem}
\newaliascnt{alg}{theorem}

\aliascntresetthe{alg}

\allowdisplaybreaks[4]

\SetKwInput{KwInput}{Input}                
\SetKwInput{KwOutput}{Output}              

\newcommand{\R}{\mathbb R}
\newcommand{\Z}{\mathbb Z}

\DeclareMathOperator{\lcm}{lcm}
\newcommand{\Q}{\mathbb Q}

\title{A polynomial time algorithm for the minimum period \\ of an Ehrhart quasi-polynomial}

\author{Feihu Liu$^{\color{blue} \dag}$, Jinlong Tang$^{\color{blue} \ddag}$, and Sihao Tao$^{\color{blue} \S}$
\\[2mm]
{\small $^{\color{blue} \dag}$ Center for Combinatorics, LPMC,}\\[-0.8ex]
{\small Nankai University, Tianjin 300071, P.R.~China}\\
{\small $^{\color{blue} \ddag, \S}$ School of Mathematical Sciences,}\\[-0.8ex]
{\small Capital Normal University, Beijing, 100048, P.R.~China}\\
{\small {\color{blue} $^\dag$} Email address: \url{liufeihu7476@163.com}}\\
{\small {\color{blue} $^\ddag$} Email address: \url{jinlong\_tang@cnu.edu.cn}}\\
{\small {\color{blue} $^\S$} Email address: \url{sihao\_tao@cnu.edu.cn}}\\
}

\date{\today}

\begin{document}

\maketitle

\begin{abstract}
For each fixed dimension, we give an algorithm that computes the minimum period of the Ehrhart quasi-polynomial of a rational polytope in time polynomial in the binary encoding length of its inequality description. This confirms a conjecture proposed by Woods in 2005.
\end{abstract}

\noindent
\begin{small}
\end{small}

\noindent
\begin{small}
\end{small}


\section{Introduction}\label{sec:intro}

Let $P$ be a nonempty \emph{rational polytope} in $\R^d$,
i.e., the convex hull of finitely many points in $\Q^d$.
If all its vertices belong to $\Z^d$, then $P$ is called
a \emph{lattice polytope}.
Ehrhart~\cite{Ehrhart1962} studied the function counting the number of integer lattice points in the $t$-th dilation of $P$, 
defined as
$$L_P(t)=\#(tP\cap\Z^d),\quad t\in\Z_{\geq0},\quad \text{where }tP:=\{t \alpha : \alpha \in P\}.$$
For a rational polytope $P$, the \emph{denominator} of $P$ is the smallest positive integer $D$ such that $DP$ is a lattice polytope.

The Ehrhart function $L_P(t)$ has attracted considerable attention; we refer to~\cite{BeckRobins} and~\cite[Chapter 4]{Stanley2012}. 
A fundamental result~\cite{Ehrhart1962} states that for any rational polytope $P$ with denominator $D$, the function $L_P(t)$ is a \emph{quasi-polynomial} in $t$ of \emph{period} $D$. This means
\[
 L_P(t)=\alpha_d(t)t^d+\cdots+\alpha_1(t)t+\alpha_0(t),
\]
where each $\alpha_i(t)$ is a periodic function $\mathbb{Z}\rightarrow \mathbb{Q}$ with period dividing $D$. 
This quasi-polynomial is the \emph{Ehrhart quasi-polynomial} of $P$. 
Equivalently, there are polynomials
$f_0,\ldots,f_{D-1}\in\Q[X]$ such that
\[
 L_P(t)=f_r(t)\qquad
 (t\in\Z_{\geq0},\ 0\leq r<D,\ t\equiv r\pmod D).
\]
These polynomials are the \emph{constituents} of $L_P$
for the period $D$.
They are unique and have degree at most $\dim P$.

Note that $D$ is a period of $L_P(t)$, but not necessarily the least period.
We denote the least positive period by $\pi(P)$.
For $P=\varnothing$, we have $L_P(t)=0$ for all $t$ and $\pi(P)=1$.

McAllister and Woods~\cite[Theorem~2.2]{McAllisterWoods2005} proved that, for every $d\geq2$ and every pair $q\mid D$ of positive integers, there is a $d$-dimensional rational polytope with denominator $D$ and minimum period $q$.
In fixed dimension, Woods~\cite[Theorem~5, Corollary~6]{Woods2005} gave a polynomial time test for a proposed period and showed that
an integer factorization oracle suffices to compute the minimum period in polynomial time. 
For other related work on periods of Ehrhart quasi-polynomials, the reader is referred to \cite{LTXZ2026,BSW,McAllisterMoriarity2017,McAllisterRochais2018,McAllister2021}.

The motivation for this paper is the following conjecture.

\begin{conjecture}{(Woods; \cite[Conjecture~7]{Woods2005})}\label{ConjectureWoods}
Fix $d$. There is a polynomial time algorithm, which, given a $d$-dimensional polytope $P$, computes the minimum period of $L_P(t)$.
\end{conjecture}

\cref{ConjectureWoods} is also contained in the well-known book \cite[Open Problem 3.45]{BeckRobins} by Beck and Robins.
The following theorem confirms this conjecture.

\begin{theorem}\label{main:theorem}
For each fixed \(d\), there is an algorithm that, given a bounded rational polytope \(P=\{x\in\mathbb R^d:Ax\leq c\}\) with integral \(A\) and \(c\), computes \(\pi(P)\) in time polynomial in the binary encoding length of \((A,c)\).
\end{theorem}

Our algorithm starts with $m=1$ and maintains $m\mid\pi(P)$
throughout. We show that whenever $m\ne\pi(P)$, finite
differences allow us to construct a nonzero periodic sequence
such that the index of any nonzero Fourier coefficient yields
a divisor $q$ of $\pi(P)$ with $q\nmid m$. We then replace
$m$ by $\lcm(m,q)$, which remains a divisor of $\pi(P)$
and is at least twice as large as $m$. Thus, at most
$\lfloor\log_2 D\rfloor$ such updates are needed to obtain
$\pi(P)$.

The paper is organized as follows. In \cref{sec:divisor},
we reduce the problem of enlarging a proper divisor of \(\pi(P)\) to locating the index of a nonzero Fourier coefficient.
In \cref{sec:fourier}, we show how to locate such an index using \(O(\log D)\) exact evaluations of suitable weights. In \cref{sec:counts}, we compute these weights in polynomial time by counting lattice points in polytopes of fixed dimension, and complete the proof of \cref{main:theorem}.

\section{Finite differences and divisors of the minimum period}\label{sec:divisor}

Let $P=\{x\in\R^d:Ax\leq c\}$ be the input polytope in
\cref{main:theorem}, where $A\in\Z^{n\times d}$ and
$c\in\Z^n$, and let $\ell$ be the binary encoding length
of $(A,c)$. As in the introduction, we denote by $L_P$ the Ehrhart
counting function of $P$, by $\pi(P)$ its minimum period,
and by $D$ the denominator of $P$ when $P$ is nonempty.

If $d=0$, then $\pi(P)=1$. Suppose $d\geq1$.
By the vertex criterion~\cite[Definition~2.9 and Theorem~2.3]{BertsimasTsitsiklis1997},
all vertices of $P$, even when $\dim P<d$, can be computed
by solving all nonsingular $d$-row subsystems of $Ax=c$
and retaining the solutions that satisfy $Ax\leq c$.  If no vertex is found, then $P=\varnothing$, since every
nonempty bounded polyhedron has a
vertex~\cite[Corollary~2.2]{BertsimasTsitsiklis1997}.
In this case, $\pi(P)=1$. We henceforth assume that $P$ is nonempty.

At most $\binom{n}{d}$ subsystems need to be tested.
By Cramer's rule, each vertex $v$ of $P$ can be written
as $v=p_v/q_v$, where $p_v\in\Z^d$, $q_v\in\Z_{\geq1}$,
and
\[
 \max\left\{q_v,|p_{v,1}|,\ldots,|p_{v,d}|\right\} \leq d!\,2^{d\ell}.
\]
In particular, since $P$ is the convex hull of its vertices,
we have
\begin{equation}\label{eq:polytope-box}
 P\subseteq\left[-d!\,2^{d\ell},d!\,2^{d\ell}\right]^d.
\end{equation}
Since $D$ divides the least common multiple of the
denominators $q_v$ and $P$ has at most $\binom{n}{d}$
vertices, we obtain
\[
 \log_2 D\leq
 \binom{n}{d}\bigl(\log_2(d!)+d\ell\bigr).
\]
Reducing all vertex coordinates to lowest terms, we obtain \(D\) as the least common multiple of their denominators.
For fixed $d$, computing the vertices of $P$ and hence its
denominator $D$ takes polynomial time in $\ell$.
If $D=1$, then $\pi(P)=1$, since $D$ is a period of $L_P$.
Henceforth, we assume $D\geq2$.

By the definitions of $f_r$ and $\alpha_j$ in \cref{sec:intro}, we have
\[
 f_r(X)=\sum_{j=0}^{d}\alpha_j(r)X^j
 \qquad(r=0,\ldots,D-1), \quad  L_P(t)=\sum_{j=0}^{d}\alpha_j(t)t^j
 \qquad(t\in\Z_{\geq0}).
\]
We extend the subscripts of $f_r$ periodically with period $D$.

For any positive integer $m$, we have the following equivalences:
\begin{equation}\label{eq:period}
 \begin{aligned}
 m\text{ is a period of }L_P
 &\iff f_{r+m}=f_r &&(r\in\Z)\\
 &\iff \alpha_j(r+m)=\alpha_j(r)
 &&(r\in\Z,\ 0\leq j\leq d).
 \end{aligned}
\end{equation}
Indeed, if $m$ is a period of $L_P$, let $g_0,\ldots,g_{m-1}$
be the corresponding constituent polynomials, with subscripts
taken modulo $m$. For each $r\in\Z$, the polynomials $f_r$
and $g_r$ both agree with $L_P$ at every nonnegative integer
congruent to $r$ modulo $\lcm(m,D)$.
Since there are infinitely many such integers, we have $f_r=g_r$.
It follows that $f_{r+m}=g_{r+m}=g_r=f_r$ for every $r\in\Z$.
Conversely, if $f_{r+m}=f_r$ for every $r\in\Z$, then
$f_0,\ldots,f_{m-1}$ are constituent polynomials of $L_P$
for the period $m$.
The second equivalence follows by comparing coefficients.
By \eqref{eq:period}, the periods of $L_P$ are precisely
the positive elements of a subgroup of $\Z$.
This subgroup is $\pi(P)\Z$, and hence $\pi(P)\mid D$.

For a positive integer $h$, we define the difference operator
$\Delta_h$ by
\[
 \Delta_h f(t)=f(t+h)-f(t),
\]
with the convention that $\Delta_h^0 f=f$.
For a $D$-periodic sequence $u$ on $\Z$, its discrete
Fourier transform and the corresponding inversion formula
are given by~\cite[Chapter~7, Theorem~1.2]{SteinShakarchi2003}
\[
 \widehat u(k)=\frac{1}{D}\sum_{t=0}^{D-1}
 u(t)e\!\left(-\frac{kt}{D}\right),
 \qquad
 u(t)=\sum_{k=0}^{D-1}\widehat u(k)e\!\left(\frac{kt}{D}\right),
\]
where $k,t\in\Z$ and $e(x)=\exp(2\pi i x)$.
The Fourier coefficients are $D$-periodic in $k$.

\begin{proposition}\label{prop:difference}
Let $s\in\{0,\ldots,d\}$ and let $m$ be a positive divisor
of $\pi(P)$. Suppose that $\Delta_m\alpha_j\equiv0$ for all
$s<j\leq d$. Then the sequence
\begin{equation}\label{eq:difference}
 b(t)=\Delta_m^{d-s+1}\Delta_D^s L_P(t)
 \qquad(t\in\Z_{\geq0})
\end{equation}
extends uniquely to a $D$-periodic integer-valued sequence
on $\Z$. Moreover,
\[
 b\equiv0\iff\Delta_m\alpha_s\equiv0,
\]
and for every $k\in\{0,\ldots,D-1\}$ such that
$\widehat b(k)\ne0$, we have
\[
 \frac{D}{\gcd(D,k)}\mid\pi(P)
 \qquad\text{and}\qquad
 \frac{D}{\gcd(D,k)}\nmid m.
\]
\end{proposition}
\begin{proof}
Since each $\alpha_j$ is $D$-periodic, we have
\[
 \Delta_D^s\bigl(\alpha_j(t)t^j\bigr)
 =\alpha_j(t)\Delta_D^s(t^j).
\]
The elementary properties of the difference operator yield
\[
 \Delta_D^s(t^j)=0\quad(j<s),\qquad
 \Delta_D^s(t^s)=s!D^s,\qquad
 \deg\bigl(\Delta_D^s(t^j)\bigr)=j-s
 \qquad(j>s).
\]
For $j>s$, since $\alpha_j$ is $m$-periodic by assumption
and $\Delta_D^s(t^j)$ has degree at most $d-s$, we have
\[
 \Delta_m^{d-s+1}\bigl(\alpha_j(t)\Delta_D^s(t^j)\bigr)
 =\alpha_j(t)\Delta_m^{d-s+1}\Delta_D^s(t^j)=0.
\]
Thus only the term with $j=s$ can contribute to $b(t)$, giving
\begin{align}\label{eq:bwithalpha}
 b(t)=s!D^s\Delta_m^{d-s+1}\alpha_s(t).
\end{align}
Hence $b$ is $D$-periodic and, by \eqref{eq:difference},
integer-valued. Its values on $\Z_{\geq0}$ therefore
uniquely determine it on $\Z$.

For any $D$-periodic sequence $u$, the shift property of the discrete Fourier transform yields
\[
 \widehat{\Delta_h u}(k)
 =\left(e\!\left(\frac{kh}{D}\right)-1\right)\widehat u(k).
\]
Applying this identity repeatedly to ~\eqref{eq:bwithalpha}, we obtain
\[
 \widehat b(k)=s!D^s \left(e\!\left(\frac{km}{D}\right)-1\right)^{d-s+1} \widehat\alpha_s(k).
\]
Since $d-s+1\geq1$, we have $\widehat b(k)=0$ if and only if
$\widehat{\Delta_m\alpha_s}(k)=0$. Fourier inversion therefore
yields $b\equiv0\iff\Delta_m\alpha_s\equiv0$.

If $\widehat b(k)\ne0$, then $\widehat\alpha_s(k)\ne0$
and $e(\frac{km}{D})\ne1$. Since $\Delta_{\pi(P)}\alpha_s\equiv0$,
the shift property gives
\[
 \left(e\!\left(\frac{k\pi(P)}{D}\right)-1\right)
 \widehat\alpha_s(k)=0.
\]
Thus, $e(\frac{k\pi(P)}{D})=1$. As the multiplicative order of
$e(\frac{k}{D})$ is $\frac{D}{\gcd(D,k)}$, we obtain
\[
 \frac{D}{\gcd(D,k)}\mid\pi(P)
 \qquad\text{and}\qquad
 \frac{D}{\gcd(D,k)}\nmid m.
\]
This completes the proof.
\end{proof}

\section{Finding a nonzero Fourier coefficient}\label{sec:fourier}

By \cref{prop:difference}, when the sequence $b$ in
\eqref{eq:difference} is nonzero, we need an index $0\leq k<D$
with $\widehat b(k)\ne0$. Since $D$ may be exponentially large in the input size,
checking all Fourier coefficients individually would not
yield a polynomial time algorithm. Instead, we construct
a search based on rational weights and conditional averages.

\subsection{A test on a finer frequency grid}
We consider an arbitrary $D$-periodic sequence
$b\colon\Z\to\R$ with $D\geq2$ and define
\[
 w_k=|\widehat b(k)|^2,\qquad
 C_j=\frac{1}{D}\sum_{t=1}^{D}b(t)b(t+j)
 \qquad(j,k\in\Z).
\]
Subscripts on $w$ are read modulo $D$. The $D$-periodicity of $b$ implies that $C_{-j}=C_j$.
Since $C_0=0$ if and only if $b\equiv0$, we henceforth
assume $C_0>0$.
The real-valuedness of $b$ implies that
$\widehat b(-k)=\overline{\widehat b(k)}$ and $w_{-k}=w_k$.
By Fourier inversion, we obtain
\begin{equation}\label{eq:correlation}
 \begin{aligned}
 C_j
 &=\frac{1}{D}\sum_{t=1}^{D}b(t)
 \sum_{k=0}^{D-1}\widehat b(k)
 e\!\left(\frac{k(t+j)}{D}\right)\\
 &=\sum_{k=0}^{D-1}\widehat b(k)
 e\!\left(\frac{kj}{D}\right)
 \left(\frac{1}{D}\sum_{t=1}^{D}b(t)
 e\!\left(\frac{kt}{D}\right)\right)\\
 &=\sum_{k=0}^{D-1}\widehat b(k)\widehat b(-k)
 e\!\left(\frac{kj}{D}\right)
 =\sum_{k=0}^{D-1}w_ke\!\left(\frac{kj}{D}\right).
 \end{aligned}
\end{equation}
In particular, we have $C_0=\sum_{k=0}^{D-1}w_k$.

Let $N$ be the least power of two satisfying $N\geq2D^2$,
so that $N<4D^2$, and let $\|x\|_{\Z}=\min_{z\in\Z}|x-z|$.
We define
\[
 F_N(x)=\frac{1}{N}\left|\sum_{r=0}^{N-1}e(rx)\right|^2,
 \qquad
 E(a)=\sum_{k=0}^{D-1}w_k
 F_N\!\left(\frac{k}{D}-\frac{a}{N}\right)
 \quad(a\in\Z),
\]
where $F_N$ is the Fej\'er kernel
~\cite[Chapter~2, Lemma~5.1]{SteinShakarchi2003}.
For $x\notin\Z$, the geometric sum formula gives
\[
 F_N(x)=\frac{1}{N}\left|\frac{1-e(Nx)}{1-e(x)}\right|^2
 =\frac{\sin^2(\pi Nx)}{N\sin^2(\pi x)}
 \leq\frac{1}{4N\|x\|_{\Z}^2},
\]
where the inequality follows from $\sin^2(\pi Nx)\leq1$
and $|\sin(\pi x)|\geq2\|x\|_{\Z}$.
If $k$ is a nearest integer to $\frac{Da}{N}$, then for
$k'\not\equiv k\pmod D$,
\[
 \left\|\frac{k'}{D}-\frac{a}{N}\right\|_{\Z}
 \geq\left\|\frac{k'-k}{D}\right\|_{\Z}
      -\left\|\frac{k}{D}-\frac{a}{N}\right\|_{\Z}
 \geq\frac{1}{D}-\frac{1}{2D}=\frac{1}{2D}.
\]
If $w_k=0$, then
$E(a)\leq\frac{D^2}{N}C_0\leq\frac12 C_0$.
We therefore obtain
\begin{equation}\label{eq:round}
 E(a)>\frac12 C_0\quad\Longrightarrow\quad w_k>0.
\end{equation}

By expanding the squared modulus in the definition of $F_N$
and collecting terms with the same difference of indices, we obtain
\[
 F_N(x)=\frac{1}{N}\left(\sum_{r=0}^{N-1}e(rx)\right)\left(\sum_{r=0}^{N-1}e(-rx)\right)=\sum_{j=1-N}^{N-1}
 \left(1-\frac{|j|}{N}\right)e(jx).
\]
Together with \eqref{eq:correlation} and the symmetry
$C_{-j}=C_j$, this yields
\begin{equation}\label{eq:energy}
 E(a)=\sum_{j=1-N}^{N-1}\left(1-\frac{|j|}{N}\right)C_j
 \cos\!\left(2\pi\frac{aj}{N}\right).
\end{equation}
In particular, we have $E(a)=E(-a)$. For $1-N\leq j\leq N-1$, it follows from the geometric sum formula that
\[
 \frac{1}{N}\sum_{a=0}^{N-1}\cos\!\left(2\pi\frac{aj}{N}\right)
 =\operatorname{Re}\left(\frac{1}{N}\sum_{a=0}^{N-1}
 e\!\left(\frac{aj}{N}\right)\right)
 =\begin{cases}
  1,&j=0,\\
  0,&j\ne0.
 \end{cases}
\]
Hence, by averaging both sides of \eqref{eq:energy}, we obtain
\[
 \begin{aligned}
 \frac{1}{N}\sum_{a=0}^{N-1}E(a)
 =\sum_{j=1-N}^{N-1}\left(1-\frac{|j|}{N}\right)C_j
 \left(\frac{1}{N}\sum_{a=0}^{N-1}
 \cos\!\left(2\pi\frac{aj}{N}\right)\right)
 =C_0.
 \end{aligned}
\]
Since $N$ is a power of two, we can successively split
each residue class modulo $M$ into two classes modulo $2M$,
starting with $M=1$ and ending with $M=N$.
At least one of the two subclasses has a mean no smaller
than that of its parent class.
If these means could be computed efficiently, we could
find an index $a$ satisfying $E(a)\geq C_0$ in $\log_2 N$ steps.
However, even when $b$ is integer-valued, the cosine factors
in \eqref{eq:energy} may be irrational.
To enable exact rational comparisons, we seek a suitable
piecewise polynomial kernel with rational coefficients
to replace the cosine.

\subsection{A piecewise polynomial kernel}

We consider an even, real-valued, $1$-periodic function
$K$ with an absolutely convergent Fourier expansion
\[
 K(x)=\sum_{\nu\in\Z}\kappa_\nu e(\nu x),
 \qquad
 \kappa_\nu=\int_0^1 K(x)e(-\nu x)\,dx.
\]
In this case, we have
$\kappa_{-\nu}=\kappa_\nu\in\R$. We define
\[
 U_N(a)=\sum_{j=1-N}^{N-1}\left(1-\frac{|j|}{N}\right)C_j
 K\!\left(\frac{aj}{N}\right).
\]
By substituting the Fourier expansion of $K$ and using
\eqref{eq:energy} and the symmetry $C_{-j}=C_j$, we obtain
\[
 U_N(a)=\sum_{\nu\in\Z}\kappa_\nu E(\nu a).
\]
The function $E$ is nonnegative by definition and satisfies
$E(-a)=E(a)$ by \eqref{eq:energy}.
If $0<\kappa_1<1$ and $\kappa_\nu\leq0$ for all
$\nu\ne\pm1$, we therefore have
\begin{equation}\label{eq:certificate}
 U_N(a)\leq\kappa_1 E(a)+\kappa_{-1}E(-a)
 =2\kappa_1E(a).
\end{equation}
Under these conditions, $U_N(a)\geq C_0$ implies
$E(a)>\frac12C_0$, which is sufficient for \eqref{eq:round}.

We further require that $K(0)=1$ and
$K(x+\frac12)=-K(x)$, which will allow us to compute
averages over residue classes recursively with overall
mean $C_0$.

A natural piecewise linear replacement for $\cos(2\pi x)$
is the triangle wave
\[
 T(x)=1-4\|x\|_{\Z},
\]
obtained by linear interpolation between the cosine values
at $0$ and $\frac12$ and extended by evenness and periodicity. However, all the nonzero Fourier coefficients of $T$ are positive.
A direct calculation gives
\[
 \widehat T(\nu)=\int_0^1T(x)e(-\nu x)\,dx
 =\begin{cases}
   \displaystyle\frac{4}{\pi^2\nu^2},&\nu\text{ odd},\\[4pt]
   0,&\nu\text{ even}.
  \end{cases}
\]
To retain positive coefficients at $\nu=\pm1$ while making
the smaller positive coefficients negative, we consider
$K_\lambda=\lambda(T*T)-T$ with $\lambda>0$, where $*$
denotes periodic convolution, defined by
\[
 (f*g)(x)=\int_0^1f(x-y)g(y)\,dy
\]
for continuous $1$-periodic functions $f$ and $g$.
By the convolution formula
~\cite[Chapter~2, Proposition~3.1(vi)]{SteinShakarchi2003},
we have
\[
 \widehat K_\lambda(\nu)
 =\widehat T(\nu)\bigl(\lambda\widehat T(\nu)-1\bigr).
\]
Thus the sign of each nonzero Fourier coefficient of
$K_\lambda$ is determined by whether $\widehat T(\nu)$
is greater or less than $1/\lambda$.
Since $(T*T)(0)=\int_0^1T(y)^2\,dy=\frac13$ and $T(0)=1$,
the normalization $K_\lambda(0)=1$ requires $\lambda=6$.
We therefore define $K=6(T*T)-T$.

\begin{lemma}\label{lem:cubic}
The function $K=6(T*T)-T$ satisfies
\[
 K=2T-T^3,\qquad K(0)=1,\qquad
 K\!\left(x+\frac12\right)=-K(x).
\]
Its Fourier series converges absolutely and uniformly to $K$,
and its Fourier coefficients satisfy
\[
 0<\kappa_1=\kappa_{-1}<1,\qquad
 \kappa_\nu\leq0\quad(\nu\ne\pm1).
\]
\end{lemma}
\begin{proof}
Since $T(x+\frac12)=-T(x)$, the integrand $T(x-y)T(y)$
is $\frac12$-periodic in $y$.
For $0\leq x\leq\frac12$, we therefore have
\[
 \begin{aligned}
 (T*T)(x)
 =2\int_0^{1/2}(1-4|x-y|)(1-4y)\,dy
 =\frac13-8x^2+\frac{32}{3}x^3.
 \end{aligned}
\]
 This gives $K=2T-T^3$ on $[0,\frac12]$.
Since both sides are even and $1$-periodic, the identity
holds on $\R$. The other two identities follow directly
from $T(0)=1$ and $T(x+\frac12)=-T(x)$.

By the convolution formula and the expression for $\widehat T(\nu)$,
we have
\[
 \kappa_\nu=
 \begin{cases}
 \displaystyle\frac{4}{\pi^2\nu^2}
 \left(\frac{24}{\pi^2\nu^2}-1\right),&\nu\text{ odd},\\[6pt]
 0,&\nu\text{ even}.
 \end{cases}
\]
The inequalities $9<\pi^2<10$ imply that
$0<\kappa_1=\kappa_{-1}<1$ and $\kappa_\nu<0$
for all odd $|\nu|\geq3$.
Moreover, $\kappa_\nu=O(|\nu|^{-2})$ as $|\nu|\to\infty$.
Since \(\sum_{\nu\in\mathbb Z}|\kappa_\nu|<\infty\) and \(K\) is continuous, its Fourier series converges absolutely and uniformly to \(K\)~\cite[Chapter~2, Corollary~2.3]{SteinShakarchi2003}.
\end{proof}

\subsection{Conditional averages and the search}

As we will show below, the mean of $U_N$ over
$\{0,\ldots,N-1\}$ is given by
\[
 \frac{1}{N}\sum_{a=0}^{N-1}U_N(a)=C_0.
\]
Consequently, there exists an index $a\in\{0,\ldots,N-1\}$
such that $U_N(a)\geq C_0$.
To find such an index efficiently, we consider the averages
of $U_N$ over residue classes.
For each positive divisor $M$ of $N$, we set $H=N/M$
and define
\[
 U_M(a)=\frac{1}{H}\sum_{h=0}^{H-1}U_N(a+hM)
 \qquad(0\leq a<M).
\]
Since $N$ is a power of two, we can successively refine
the residue classes using the moduli $1,2,4,\ldots,N$.
For $M<N$, the class $a$ modulo $M$ is partitioned into
two equally large classes, represented by $a$ and $a+M$
modulo $2M$. Hence, we have
\begin{equation}\label{eq:split}
 U_M(a)=\frac{U_{2M}(a)+U_{2M}(a+M)}{2}.
\end{equation}

The advantage of splitting residue classes rather than
consecutive intervals is that the identity
$K(x+\frac12)=-K(x)$ simplifies the computation of
the conditional averages. More precisely, we have
\begin{equation}\label{eq:score}
 U_M(a)=\sum_{j=1-M}^{M-1}
 \left(1-\frac{|j|}{M}\right)
 C_{Hj}K\!\left(\frac{aj}{M}\right).
\end{equation}
We prove \eqref{eq:score} by induction along \(M=N,N/2,\ldots,1\).
The case $M=N$ follows directly from the definition of $U_N$.
For the induction step, we assume that \eqref{eq:score}
holds at $2M$. Since $N/(2M)=H/2$, it follows from \eqref{eq:split} that 
\[
 \begin{aligned}
 U_M(a)
 =\sum_{j=1-2M}^{2M-1}
 \left(1-\frac{|j|}{2M}\right)C_{Hj/2}
 \cdot\frac12\left[
 K\!\left(\frac{aj}{2M}\right)
 +K\!\left(\frac{aj}{2M}+\frac{j}{2}\right)
 \right].
 \end{aligned}
\]
Since $K$ is $1$-periodic and satisfies
$K(x+\frac12)=-K(x)$, the two terms in brackets
are negatives of each other when $j$ is odd
and are equal when $j$ is even.
By substituting $j=2u$, we obtain
\[
 U_M(a)=\sum_{u=1-M}^{M-1}
 \left(1-\frac{|u|}{M}\right)
 C_{Hu}K\!\left(\frac{au}{M}\right),
\]
which establishes \eqref{eq:score} at $M$ and completes
the induction. In particular, since $K(0)=1$, we have
\[
 \frac{1}{N}\sum_{a=0}^{N-1}U_N(a)=U_1(0)=C_0,
\]
as claimed.

\begin{proposition}\label{prop:search}
Suppose that $C_0>0$ is known and the weights in
\eqref{eq:score} can be evaluated exactly. Then an index
$k\in\{0,\ldots,D-1\}$ with $w_k>0$ can be found using
$\log_2 N$ additional weight evaluations and $O(\log N)$
exact additions, subtractions and comparisons of weight values.
\end{proposition}
\begin{proof}
We start at $(M,a)=(1,0)$ with weight $C_0$.
At each step with $M<N$, we evaluate $U_{2M}(a)$.
If $U_{2M}(a)\geq U_M(a)$, we replace $(M,a)$ by $(2M,a)$.
Otherwise, we replace it by $(2M,a+M)$, whose weight is
$2U_M(a)-U_{2M}(a)$ by \eqref{eq:split}.
In either case, the weight does not decrease.
After $\log_2 N$ steps, we reach $M=N$ with
$U_N(a)\geq C_0$.

By \cref{lem:cubic} and \eqref{eq:certificate}, we have
\[
 E(a)\geq\frac{1}{2\kappa_1}C_{0}>\frac{1}{2}C_{0}.
\]
It follows from \eqref{eq:round} that $w_k>0$ for
\[
 k\equiv\left\lceil\frac{Da}{N}-\frac12\right\rceil\pmod D,
 \qquad 0\leq k<D.
\]
The index $k$ can be computed using only integer arithmetic.
\end{proof}

\section{Computation by lattice-point counting}
\label{sec:counts}

In this section, we specialize the search developed in
\cref{sec:fourier} to the sequence $b$ defined in
\eqref{eq:difference}. Fix $s\in\{0,\ldots,d\}$ and a
positive divisor $m$ of $\pi(P)$ satisfying the hypotheses
of \cref{prop:difference}. By that proposition, $b$ extends
to a $D$-periodic integer-valued sequence. Throughout this
section, the quantities $C_j$ and $U_M(a)$ refer to this
particular sequence $b$.

We show that $C_0$ and the weights $U_M(a)$ can be computed
by counting lattice points. For every integer $t\geq0$,
expanding the difference operators in \eqref{eq:difference}
by the binomial theorem gives
\begin{equation}\label{eq:shifts}
 b(t)=\sum_{i=0}^{d-s+1}\sum_{p=0}^{s}
 (-1)^{d+1-i-p}\binom{d-s+1}{i}\binom{s}{p}
 L_P(t+im+pD).
\end{equation}
This expansion has $J_s=(d-s+2)(s+1)$ terms. We represent each summand $B L_P(t+\tau)$ in
\eqref{eq:shifts} by the pair $(B,\tau)$, where $B$
is its coefficient and $\tau$ records the shift in
the argument of $L_P$. Repeated summands are counted separately. Using $\binom{r}{i}\leq2^r$ and $m\leq D$, we have
$|B|\leq2^{d+1}$ and $0\leq\tau\leq(d+1)D$.

\begin{proposition}\label{prop:counts}
For the sequence $b$ defined in \eqref{eq:difference},
$C_0$ can be computed using at most $J_s^2$ counts of
lattice points in dimension $2d+1$. Once $C_0$ is known,
each weight $U_M(a)$ in \eqref{eq:score} can be computed
using at most $4J_s^2$ counts of lattice points in
dimension at most $2d+7$.
For fixed $d$, both computations take time polynomial
in $\ell$. Moreover, $DN^4U_M(a)$ is an integer whose
bit length is polynomially bounded in $\ell$.
\end{proposition}

\begin{proof}
By definition, $C_0=\frac{1}{D}\sum_{t=1}^D b(t)^2$.
Substituting \eqref{eq:shifts} and expanding the square,
we obtain
\[
 C_0=\frac1D\sum_{(B,\tau),(B',\tau')}
 BB'\sum_{t=1}^D
 L_P(t+\tau)L_P(t+\tau'),
\]
where the outer sum runs over all ordered pairs of
summands in \eqref{eq:shifts}. For each ordered pair $(B,\tau),(B',\tau')$, the sum
$\sum_{t=1}^{D}L_P(t+\tau)L_P(t+\tau')$
equals the number of integer points $(t,X,Y)\in\Z^{1+2d}$
satisfying
\begin{align}\label{eq:polytopeC_0}
 1\leq t\leq D,\qquad
 AX\leq(t+\tau)c,\qquad
 AY\leq(t+\tau')c.
\end{align}
Thus, the contribution of each ordered pair to $C_0$
is $\frac{BB'}{D}$ times the corresponding number of lattice points.
Since there are $J_s^2$ ordered pairs, $C_0$ can be
computed using at most $J_s^2$ lattice-point counts
in dimension $2d+1$.

Since $C_{-j}=C_j$ and $K$ is even, it follows from \eqref{eq:score} that
\[
 U_M(a)=C_0+\frac{2}{D}\sum_{j=1}^{M-1}\sum_{t=1}^{D}
 \left(1-\frac{j}{M}\right)b(t)b(t+Hj)
 K\!\left(\frac{aj}{M}\right),
\]
where $H=N/M$. For $M=1$, we already have $U_1(0)=C_0$.
Henceforth, we assume $M>1$.
By substituting \eqref{eq:shifts} into both factors of $b$, we obtain
\[
\begin{aligned}
 U_M(a)-C_0
 =\frac{2}{DM}
 \sum_{(B,\tau),(B',\tau')}BB'
 \sum_{t=1}^{D}\sum_{j=1}^{M-1}
 &\left(M-j\right)
 K\!\left(\frac{aj}{M}\right)
 \cdot L_P(t+\tau)L_P(t+Hj+\tau'),
\end{aligned}
\]
where the outer sum runs over all ordered pairs of summands
in \eqref{eq:shifts}.
For a fixed ordered pair $(B,\tau),(B',\tau')$, we consider the polytope in the variables
$(t,j,z,X,Y)$ defined by
\begin{equation}\label{eq:base}
 \begin{gathered}
 1\leq t\leq D,\quad 1\leq j\leq M-1,\quad
 0\leq aj-Mz\leq M-1,\\
 AX\leq(t+\tau)c,\qquad AY\leq(t+Hj+\tau')c.
 \end{gathered}
\end{equation}
For each integer $j$, the unique integer $z$ is
$\lfloor \frac{aj}{M}\rfloor$. At an integer point of
\eqref{eq:base}, we set $\rho=\min\{aj-Mz,M-(aj-Mz)\}$. 
Then $\|\frac{aj}{M}\|_{\Z}=\frac{\rho}{M}$. From \cref{lem:cubic}, we get
\[
 K\!\left(\frac{aj}{M}\right)
 =\sum_{r=0}^{3}\gamma_r\left(\frac{\rho}{M}\right)^r,
 \qquad (\gamma_0,\gamma_1,\gamma_2,\gamma_3)=(1,4,-48,64).
\]
We represent the factors $M-j$ and $\rho^r$ by auxiliary coordinates. For each $r\in\{0,1,2,3\}$, let $Q_r$ be the polytope
obtained by adjoining the following inequalities to
\eqref{eq:base}:
\[
 1\leq u\leq M-j,\qquad
 1\leq y_i,\quad y_i\leq aj-Mz,\quad y_i\leq M-(aj-Mz)
 \quad(1\leq i\leq r).
\]
Each integer point of the polytope in \eqref{eq:base}
admits exactly $(M-j)\rho^r$ choices of the auxiliary
integer coordinates $(u,y_1,\ldots,y_r)$.
For \(r=0\), the empty tuple of \(y\)-coordinates contributes one choice, while \(u\) still has \(M-j\) choices. We set \(\rho^0=1\), including when \(\rho=0\).
The contribution of the pair $(B,\tau),(B',\tau')$ to $U_M(a)-C_0$ is therefore
\[
 \frac{2BB'}{DM}\sum_{r=0}^{3}\frac{\gamma_r}{M^{r}}\,
 \#\bigl(Q_r\cap\Z^{2d+4+r}\bigr).
\]
Since there are $J_s^2$ ordered pairs and each requires
at most four lattice-point counts in dimension at most
$2d+7$, each weight $U_M(a)$ can be computed using at most
$4J_s^2$ such counts, as claimed.

Barvinok's algorithm~\cite[p.~769]{Barvinok1994}
(see also \cite[Algorithm~5.2]{BarvinokPommersheim1999})
computes the number of lattice points in a bounded rational
polytope in time polynomial in the binary encoding length
of its inequality description, provided that the ambient
dimension is fixed.

Each polytope constructed above has ambient dimension at
most $2d+7$ and is described by $2n+O_d(1)$ inequalities.
Since $0\leq a<M\leq N<4D^2$, $H\leq N$,
$0\leq\tau,\tau'\leq(d+1)D$, and $\log_2 D$ is polynomially
bounded in $\ell$ by \cref{sec:divisor}, all coefficients
have polynomial bit length in $\ell$. Together with
$n=O(\ell)$, this ensures that the entire inequality
description has polynomial bit length for fixed $d$.

In both \eqref{eq:polytopeC_0} and \eqref{eq:base},
all dilation factors lie in $[1,N+(d+2)D]$.
Then by \eqref{eq:polytope-box}, each coordinate of $X$ and $Y$
is bounded in absolute value by
\[
 (N+(d+2)D)d!\,2^{d\ell}.
\]
Moreover, $-1<z<M$, and the remaining coordinates are
bounded in absolute value by $\max\{D,M\}$.
Thus each polytope is bounded and contained in a box
whose side lengths have polynomial bit length in $\ell$.
Since the ambient dimension is fixed, the number of
lattice points in each polytope also has polynomial bit length.

By Barvinok's algorithm, each required count can therefore
be computed in time polynomial in $\ell$.
The formulas for $C_0$ and $U_M(a)$ involve only $O_d(1)$
rational arithmetic operations on counts and coefficients
of polynomial bit length. Hence both computations take
polynomial time in $\ell$. These formulas also give
\[
 DC_0\in\Z,\qquad DM^4U_M(a)\in\Z.
\]
Since $M\mid N$ and $DN^4$ has polynomial bit length in
$\ell$, the integer $DN^4U_M(a)$ also has polynomial bit length.

\end{proof}

\begin{proof}[Proof of \cref{main:theorem}]
By the discussion in \cref{sec:divisor}, we may assume
that $d\geq1$, $P\ne\varnothing$, and $D\geq2$.
We initialize $(s,m)=(d,1)$ and maintain the invariant
\[
 m\mid\pi(P),\qquad
 \Delta_m\alpha_j\equiv0\quad(s<j\leq d).
\]
At each step with $s\geq0$, we compute $C_0$ for the
sequence $b$ in \eqref{eq:difference} by \cref{prop:counts}.
If $C_0=0$, then $b\equiv0$, and \cref{prop:difference}
gives $\Delta_m\alpha_s\equiv0$. We decrease $s$ by one
and leave $m$ unchanged, preserving the invariant.

If $C_0>0$, we apply \cref{prop:search} to find an index $k$
with $\widehat b(k)\ne0$. By \cref{prop:difference},
the integer
\[
 q=\frac{D}{\gcd(D,k)}
\]
satisfies $q\mid\pi(P)$ and $q\nmid m$. We replace $m$
by $m'=\lcm(m,q)$ and leave $s$ unchanged.
Since both $m$ and $q$ divide $\pi(P)$, we have
$m'\mid\pi(P)$. Moreover, $m\mid m'$ implies that each
$\alpha_j$ with $s<j\leq d$ is also $m'$-periodic.
Thus the invariant is preserved.

Since $q\nmid m$, each update of $m$ satisfies $m'\geq2m$.
Together with $m\mid\pi(P)\mid D$, this implies that
the number $R$ of such updates satisfies
\[
 R\leq\lfloor\log_2 D\rfloor.
\]
Every other step decreases $s$ by one, so the algorithm
terminates after $d+1$ decreases of $s$.
At termination, $s=-1$ and $\Delta_m\alpha_j\equiv0$
for all $0\leq j\leq d$. By \eqref{eq:period}, $m$ is
a period of $L_P$. Since $m\mid\pi(P)$, we conclude
that $m=\pi(P)$.

We now analyze the running time.
The algorithm requires $d+1+R$ evaluations of $C_0$.
By \cref{prop:search}, it also requires $R\log_2 N$
additional weight evaluations and $O(R\log N)$
arithmetic operations and comparisons of weight values.
Since $J_s\leq\lfloor(d+3)^2/4\rfloor$,
\cref{prop:counts} implies that the total number of calls
to Barvinok's algorithm is at most
\[
 \left\lfloor\frac{(d+3)^2}{4}\right\rfloor^{\!2}
 \left[d+1+(1+4\log_2 N)\lfloor\log_2 D\rfloor\right].
\]
For fixed $d$, this bound is polynomial in $\ell$,
since $\log_2 N<2+2\log_2 D$ and $\log_2 D$ is
polynomially bounded in $\ell$ by \cref{sec:divisor}.

By \cref{prop:counts}, each weight evaluation takes
polynomial time in $\ell$, and all weights can be
represented with the common denominator $DN^4$
and integer numerators of polynomial bit length in $\ell$.
Consequently, the arithmetic operations and comparisons
in \cref{prop:search} can also be performed exactly
in polynomial time in $\ell$.

The preliminary computations in \cref{sec:divisor},
the construction of $N$, the rounding step in
\cref{prop:search}, and the gcd and lcm computations
all take polynomial time in $\ell$.
Thus the algorithm computes $\pi(P)$ in polynomial time
without integer factorization.
\end{proof}






\vspace{5mm}
\noindent
{\small \textbf{Acknowledgments:}}
Feihu Liu was partially supported by the Postdoctoral Fellowship Program and China Postdoctoral Science Foundation (Grant No. BX2026002).

\noindent{\small \textbf{Declaration of AI Assistance:}}
During the preparation of this manuscript, the authors used ChatGPT to assist in exploring possible approaches, checking technical details, and improving the exposition. All mathematical arguments, computations, proofs, and results were independently verified by the authors. The authors take full responsibility for the content of this manuscript.

\end{document}